\documentclass[12pt]{amsproc}
\usepackage[reversemp,paperwidth=210mm,paperheight=297mm,
  top=26mm,headheight=5.5pt,headsep=5.6mm,
  text={31pc,194.25mm},marginparsep=5mm,marginparwidth=12mm,
  bindingoffset=6mm,footskip=10mm]{geometry}
\usepackage{lmodern}
\usepackage[english]{babel}
\usepackage{amscd}
\usepackage{amsmath,amsthm,amssymb,amsfonts}
\ExplSyntaxOn
\cs_new_eq:cc { aligned* } { align* }
\cs_new_eq:cc { endaligned* } { endalign* }
\ExplSyntaxOff
\usepackage{mathtools}
\usepackage{euler}
\usepackage{MnSymbol}
\usepackage[bookmarks=false]{hyperref}
\usepackage[backend=biber,style=alphabetic,url=true,eprint=true]{biblatex}
\usepackage{csquotes}
\usepackage{tikz-cd}
\usepackage{enumitem}
\usepackage{verbatim,xcolor}
\usepackage{calligra}

\makeatletter
\let\@fnsymbol\@arabic
\makeatother

\theoremstyle{plain}
\newtheorem{theorem}{Theorem}[section]
\newtheorem{proposition}[theorem]{Proposition}

\newtheorem{corollary}[theorem]{Corollary}
\newtheorem{lemma}[theorem]{Lemma}
\newtheorem{remark}[theorem]{Remark}

\newtheorem{definition}[theorem]{Definition}
\newtheorem{example}[theorem]{Example}

\theoremstyle{definition}
\newtheorem{construction}[theorem]{Construction}
\theoremstyle{plain}
\newcommand{\assign}{:=}

\newcommand{\Sym}{\textup{Sym}}
\newcommand{\I}[2]{I_{#1,#2}}
\newcommand{\J}[2]{J_{#1,#2}}
\newcommand{\K}[2]{K_{#1,#2}}
\def\AA{\mathbb{A}}

\def\KK{\mathbb{K}}

\def\mf{\mathfrak{m}}

\def\PP{\mathbb{P}}

\DeclareMathOperator*{\Cone}{Cone}

\DeclareMathOperator*{\HP}{HP}

\DeclareMathOperator*{\Coker}{coker}

\DeclareMathOperator*{\Proj}{Proj}

\DeclareMathOperator*{\reg}{reg}

\DeclareMathOperator*{\sat}{sat}

\DeclareMathOperator*{\Tor}{Tor}

\author[Xin Hong]{Xin Hong$^1$}
\author[Yi-Song Huang]{Yi-Song Huang$^1$}
\title[Lattices of Ideals and Regularity]{Lattices of Ideals and Castelnuovo--Mumford Regularity}

\begin{document}

\begin{abstract}
We study the Castelnuovo--Mumford regularity of ideals in lattices generated by finite families of linear ideals under sum and intersection. For general linear ideals $P_1,\ldots,P_k$, we show that every ideal in the lattice they generate has regularity at most that of $P_1\cap\cdots\cap P_k$. A key ingredient is distributivity after localization away from the homogeneous maximal ideal. Over an arbitrary commutative ring, we show that strong Tor-independence implies distributivity and that distributivity ensures exactness of a generalization of sum and intersection complexes that we introduce. For linear forms $\ell_1,\ldots,\ell_N$ in general linear position, we compute the Hilbert polynomials of subspace arrangements defined by ideals in the lattice generated by $(\ell_1),\ldots,(\ell_N)$. Our formula extends Derksen's formula for transversal subspace arrangements. Finally, for generalized star configurations, we obtain a regularity bound for the associated intersection-of-sums, sum-of-intersections, and sum-of-products ideals. For the sum-of-products ideal in particular, we give a primary decomposition.
\end{abstract}

\maketitle
\begingroup
\renewcommand{\thefootnote}{}
\footnotetext[0]{\noindent $^1$ Academy of Mathematics and Systems Science, Chinese Academy of Sciences, No. 55 Zhongguancun East Road, Beijing, 100190, China.}
\footnotetext[0]{\noindent Emails: \texttt{hongxin@amss.ac.cn}, \texttt{huangyisong@amss.ac.cn}}
\footnotetext[0]{\noindent Work supported by the National Key R\&D Program of China under Grant No. 2023YFA1009402.}
\footnotetext{No AI tools have been used for the generation of the content of this manuscript.}
\endgroup
\tableofcontents

\section{Introduction}

\subsection{Subspace arrangements}
Subspace arrangements are families of finitely many subspaces in a vector space or a projective space. In recent decades, their algebraic aspects  have been extensively investigated \cite{Bjorner2005subspace,Schenck2013Arrangements,Teitler2015Bipartite}. As a landmark in the study of their Castelnuovo--Mumford regularity, Derksen and Sidman proved that the regularity of any subspace arrangement is at most the number of its components \cite{derksen2002}.  For certain types of subspace arrangements, this regularity can be substantially smaller. For instance, Benedetti, Di Marca, and Varbaro express the regularity of an arithmetically Gorenstein line arrangement with planar singularities in terms of its incidence graph \cite[Theorem~1.3]{Benedetti2018regularity}. Another fundamental invariant is the Hilbert polynomial, for which Derksen obtained a formula in the case of linearly general subspace arrangements \cite[Corollary~3.4]{derksen2007Hilbert}. Given a subspace arrangement, taking intersections of the members gives rise to a class of subspace arrangements associated to the original one. For these special arrangements we study their Hilbert polynomials and regularities. 

\subsection{Lattices generated by linear ideals}
The study of these associated arrangements naturally leads us to consider lattices generated by linear ideals.
Let $S=\KK[x_0,\ldots,x_n]$ be a standard graded polynomial ring over an infinite field. Given ideals $P_1,\ldots,P_k$ generated by linear forms in $S$, let $\mathcal{L}$ be the lattice generated by them under sum and intersection. In section~\ref{sec:general-linear-ideal-lattices}, we prove results on the regularity and Hilbert polynomials of ideals in $\mathcal{L}$. 

Our first main result (proved in Theorem~\ref{thm:lattice-regularity-comparison}) gives the regularity comparison between all the ideals in $\mathcal{L}$ and $P_1\cap \cdots\cap P_k$.
\begin{theorem}
Assume $P_1,\ldots,P_k$ are generated by disjoint subsets of a finite collection of general linear forms. For every $Q\in \mathcal{L}$, we have 
\(
\reg(Q)\le \reg(P_1\cap \cdots \cap P_k).
\)
\end{theorem}
Thus the regularity of the original subspace arrangement controls that of all ideals in $\mathcal{L}$, in particular providing a uniform bound for the regularity of all subspace arrangements associated to the original one.

Our second main result gives a Hilbert polynomial formula for every ideal in the lattice $\mathcal{L}_0$ generated by $(\ell_1),\ldots,(\ell_N)$, where $\ell_1,\ldots,\ell_N$ form a linearly general family of linear forms. We prove in Subsection~\ref{subsec:HP-formula} the following conclusions:
\begin{theorem}
For every $Q\in \mathcal{L}_0$,
\begin{enumerate}
    \item there is a unique collection of pairwise incomparable nonempty subsets $B_1,\ldots,B_s\subseteq [N]$, with $|B_i|\leq n$, such that
    \[Q^{\sat}=\bigcap_{i=1}^s(\ell_j:j\in B_i).\]
    \item The Hilbert polynomial of $S/Q$ is given by
    \[
    \HP(S/Q)(u)=\sum_{\substack{\varnothing\ne A\subseteq[s]\\|B_A|\leq n}}
    (-1)^{|A|-1}\binom{u+n-|B_A|}{n-|B_A|},
    \qquad B_A=\bigcup_{i\in A}B_i.
    \]
\end{enumerate}
\end{theorem}
When the subsets $B_1,\ldots,B_s$ are pairwise disjoint,
the associated subspace arrangement is linearly general, and the above formula recovers Derksen's formula
\cite[Corollary~3.4]{derksen2007Hilbert}.
Allowing the subsets $B_i$ to overlap extends the formula
to a class of special subspace arrangements.

\subsection{Sum and intersection complexes}
A central ingredient in obtaining these results is the
distributivity of the lattice after localization away
from the homogeneous maximal ideal. This property connects strong Tor-independence with
the exactness of certain complexes associated to a
family of ideals.
The sum and intersection complexes associated to a finite family of ideals provide homological tools for studying the ideals in the lattice they generate. Related complexes built from intersections and products of ideals were introduced by Sidman in \cite[Chapter~IV]{sidman2002Thesis} and then used by Derksen to study Hilbert series of subspace arrangements \cite[Section~4]{derksen2007Hilbert}. The two complexes were also studied by Maszczyk in the setting of subgroups of an abelian group \cite{maszczyk2008Distributive}. Banerjee, Chardin, and Holanda \cite{banerjee2022product} developed a theory of multiple Tor modules and introduced the notion of strong Tor-independence recently which gives a sufficient condition for the exactness of the sum and product complexes. More recently, Conca and Tsakiris used the sum complex to study the Hilbert polynomials and local cohomology modules of subspace arrangements \cite{conca2026Complex}.

In Section~\ref{sec:distributivity}, we introduce the $c$-fold sum complex $\mathbb{S}_{k,c}^\bullet$ and intersection complex $\mathbb{I}^{k,c}_\bullet$, which recover the ordinary sum and intersection complexes, respectively, when $c=1$.
Theorems~\ref{thm:strong-tor-lattice} and~\ref{thm:fold-exact} give the following result.
\begin{theorem}
Let $P_1,\ldots,P_k$ be ideals in a commutative ring $R$. 
\begin{enumerate}
    \item If $P_1,\ldots,P_k$ are strongly Tor-independent, then the lattice $\mathcal{L}$ they generate is distributive.
    \item If $P_1,\ldots,P_k$ are contained in a distributive lattice of ideals, then the $c$-fold sum and intersection complexes associated to $P_1,\ldots,P_k$ are exact for every $1\leq c\leq k$.
\end{enumerate}
\end{theorem}
Given generators of the strongly Tor-independent ideals $P_1,\ldots,P_k$ and a lattice expression for $Q$, we show how to construct generators of $Q$.

\subsection{Generalized star configurations}
Among the ideals in the lattice generated by ideals $P_1,\ldots,P_k$ with linear generators, three families are of particular interest. For $1\leq c\leq k$, we set
\begin{align*}
I_{k,c}&\assign \bigcap_{\substack{A\subseteq[k]\\|A|=c}}\left(\sum_{i\in A}P_i\right),\\
K_{k,c}&\assign \sum_{\substack{A\subseteq[k]\\|A|=k-c+1}}\left(\bigcap_{i\in A}P_i\right),\\
J_{k,c}&\assign \sum_{\substack{A\subseteq[k]\\|A|=k-c+1}}\left(\prod_{i\in A}P_i\right).
\end{align*}
These three ideals satisfy
\[
J_{k,c}\subseteq K_{k,c}\subseteq I_{k,c}.
\]
The second inclusion becomes an equality whenever
$\mathcal{L}$ is distributive.
Moreover, under strong Tor-independence, the three
ideals coincide by Theorem~\ref{thm:strong-tor-lattice} and Corollary~\ref{cor:strong-tor-intersection-product}.
It is natural to study their algebraic
properties for arbitrary families of linear ideals.
The ideal $I_{k,c}$ defines the union of the $c$-fold intersections of the subspaces defined by the $P_i$, which we call a \emph{generalized star configuration}. For $1\leq c\leq n$, if the $P_i$ define hyperplanes meeting properly, we recover the classical star configuration of codimension $c$ \cite{geramita2013Star,park2014Star,tohaneanu2019Conjecture,burity2020Fold}. Recently, the authors and Tsakiris used star configurations to study the regularity of general subspace arrangements \cite{hong2026Sublinear}.

In Section~\ref{sec:generalized-star}, we study the properties of $I_{k,c},J_{k,c}$ and $K_{k,c}$, extending several classical results in the case $c=1$. Using the approximation method introduced in \cite{derksensidman2004}, we obtain the common regularity bound (Proposition~\ref{prop:reg-IJK}):
\begin{theorem} For every $1\le c\le k$, we have
\[
\max\{\reg(I_{k,c}),\reg(K_{k,c}),\reg(J_{k,c})\}\leq k-c+1
\]
\end{theorem}
We also give a primary decomposition of $J_{k,c}$ (Proposition~\ref{prop:prim-dec}), extending the product formula of Conca and Herzog \cite{conca2003Castelnuovo}.
\begin{theorem}
A possibly redundant primary decomposition of $J_{k,c}$ is given by
\[
J_{k,c}=
\bigcap_{\substack{A\subseteq[k]\\|A|\geq c}}
\left(\sum_{i\in A}P_i\right)^{|A|-c+1}.
\]
\end{theorem}
Finally, we identify the positive-degree part of local cohomology modules of $S/I_{k,c}$ with the cohomology modules of the $c$-fold sum complex (Theorem~\ref{thm:identify-local-coh}).
\begin{theorem}
Assume $P_1,\cdots,P_k$ form a linearly general family of ideals generated by linear forms.
Then for all $\nu > 0$, there is an isomorphism
\begin{align*}
[H^p(\mathbb{S}_{k,c})]_{\nu} \cong H_{\mathfrak{m}}^{p}(S/I_{k,c})_{\nu}.
\end{align*}
\end{theorem}

\section*{Acknowledgments}
We are grateful to Aldo Conca, whose conjectures on the regularity of $I_{k,c}$ and $J_{k,c}$ and the primary decomposition of $J_{k,c}$ motivated this work.
We also thank Manolis C. Tsakiris for his insightful comments and valuable suggestions on both the mathematical content and the exposition of this paper.

\section{Preliminaries}
\subsection{Notation and conventions}
For $k\geq1$, set $[k]\assign\{1,\ldots,k\}$. Write $|A|$ for the cardinality of a set $A$.
Throughout the article, $S=\KK[x_0,\ldots,x_n]$ is a standard graded polynomial ring over an infinite field $\KK$, with homogeneous maximal ideal $\mf=(x_0,\ldots,x_n)$. For a graded $S$-module $M$, denote by $[M]_t$ its degree-$t$ component.

For a homogeneous ideal $P$ of $S$, define its saturation and saturation index by
\begin{align*}
P^{\mathrm{sat}}&\assign P:\mf^\infty
=\bigcup_{q\geq0}(P:\mf^q),\\
\sat(P)&\assign\min\{s\geq0:[P]_t=[P^{\mathrm{sat}}]_t
\text{ for every }t\geq s\}.
\end{align*}
The ideal $P$ is saturated if $P=P^{\mathrm{sat}}$.

The Castelnuovo--Mumford regularity of a finitely generated graded $S$-module $M$ is defined as
\[
\reg(M)\assign\max\{p+q:[H_{\mf}^p(M)]_q\neq0\}.
\]
with the convention $\reg(0)=-\infty$.

\subsection{Lattices and distributivity}
We recall some basic notions and results of lattice theory, which will be used in the sequel. For more details, see \cite{birkhoff1940Lattice}.

\begin{definition}
A \emph{lattice} is a partially ordered set $\mathcal{L}$ in which every pair of elements $a,b\in\mathcal{L}$ has a greatest lower bound $a\wedge b$, called its \emph{meet}, and a least upper bound $a\vee b$, called its \emph{join}.

A nonempty subset of $\mathcal{L}$ closed under meet and join is called a \emph{sublattice} of $\mathcal{L}$. Given a nonempty subset $X\subseteq\mathcal{L}$, the \emph{sublattice generated by $X$} is the smallest sublattice of $\mathcal{L}$ containing $X$.

\end{definition}

\begin{definition}
A lattice $(\mathcal{L},\wedge,\vee)$ is called \emph{modular} if it satisfies the \emph{modular law}
\[
(a\wedge b)\vee c=a\wedge(b\vee c)
\qquad(a,b,c\in\mathcal{L},\ c\leq a).
\]
It is called \emph{distributive} if the following identities hold for all $a,b,c\in\mathcal{L}$
\begin{align*}
a\wedge(b\vee c)&=(a\wedge b)\vee(a\wedge c), \tag{$\dagger$}\label{eq:distributive-law-meet}\\
a\vee(b\wedge c)&=(a\vee b)\wedge(a\vee c). \tag{$\ddagger$}\label{eq:distributive-law-join}
\end{align*}
\end{definition}

In proving the distributivity of a modular lattice, the following criterion turns out to be useful. 
\begin{lemma}[{\cite[Theorem~6]{Jonsson1955}}]\label{lem:jonsson-criterion}
    Let $B$ and $C$ be distributive sublattices of a modular lattice $\mathcal{L}$. The sublattice generated by $B\cup C$ is distributive if and only if
    \begin{align*}
    (b_1\vee b_2)\wedge c
    &=(b_1\wedge c)\vee(b_2\wedge c)
    &&(b_1,b_2\in B,\ c\in C),\\
    (c_1\vee c_2)\wedge b
    &=(c_1\wedge b)\vee(c_2\wedge b)
    &&(c_1,c_2\in C,\ b\in B).
    \end{align*}
\end{lemma}

\subsection{Strong Tor-independence}
Recall the definition of multiple Tor modules and strong Tor-independence from \cite{banerjee2022product}.

Let $R$ be a ring and let $M_1,\ldots,M_s$ be $R$-modules. For each $i$, choose a free resolution $F^{(i)}_\bullet$ of $M_i$. Their multiple Tor modules are defined as
\[
{\Tor}_q^R(M_1,\ldots,M_s)
:=H_q\bigl(F^{(1)}_\bullet\otimes_R\cdots\otimes_R F^{(s)}_\bullet\bigr),
\]
where the tensor product is taken as a total complex. This definition does not depend on the choices of free resolutions.

In the following, let $P_1,\ldots,P_k$ be ideals of $R$.

\begin{definition}[{\cite[Definition~4.2]{banerjee2022product}}]
$P_1,\ldots,P_k$ are called \emph{Tor-independent} if ${\Tor}_q^R(R/P_1,\ldots,R/P_k)=0$ for all $q>0$.They are \emph{strongly Tor-independent} if every nonempty subfamily is Tor-independent.
\end{definition}

The condition of strong Tor-independence can be characterized in terms of pairwise Tor-independence of certain ideals, as follows.
\begin{lemma}
\label{lem:strong-tor-criterion}
Write $K_A\assign\sum_{i\in A}P_i$ for every nonempty $A\subseteq[k]$.
The following conditions are equivalent.
\begin{enumerate}
    \item The family $P_1,\ldots,P_k$ is strongly Tor-independent.
    \item For every $j_1>\cdots>j_p$ in $[k]$ with $p\geq2$, the
    ideals $P_{j_1}$ and $P_{j_2}+\cdots+P_{j_p}$ are Tor-independent.
    \item For all disjoint nonempty $A,B\subseteq[k]$, the ideals
    $K_A$ and $K_B$ are Tor-independent.
\end{enumerate}
\end{lemma}

\begin{proof}
The equivalence of \textup{(1)} and \textup{(2)} is
\cite[Remark~4.3]{banerjee2022product}. Taking
$A=\{j_1\}$ and $B=\{j_2,\ldots,j_p\}$ shows that
\textup{(3)} implies \textup{(2)}.

Assume \textup{(1)}, and let $A,B\subseteq[k]$ be disjoint and nonempty. For each $i$, choose a free resolution $F^{(i)}_\bullet$ of $R/P_i$. For $\emptyset\ne C\subseteq[k]$, let $F_{C,\bullet}$ be the total tensor product of the $F^{(i)}_\bullet$ with $i\in C$.
By \textup{(1)}, $F_{C,\bullet}$ has zero homology modules in all positive homological degrees, while its zeroth homology is $\bigotimes_{i\in C}(R/P_i)\cong R/K_C$. So $F_{C,\bullet}$ is a free resolution of $R/K_C$. Since $A$ and $B$ are disjoint, $F_{A,\bullet}\otimes_R F_{B,\bullet}\cong F_{A\cup B,\bullet}$.
Thus, for every $q>0$,
\[
{\Tor}_q^R(R/K_A,R/K_B)
\cong H_q(F_{A\cup B,\bullet})=0.
\]
This proves \textup{(3)}.
\end{proof}

\subsection{Homological notions up to finite length}
\label{subsec:Notion-finite-length}
In the graded setting, it is natural to consider homological vanishing up to modules of finite length, because finite length modules are invisible on the projective scheme $\operatorname{Proj}(S)$, exhibited by the following basic fact.

\begin{lemma}\label{lem:graded-finite-length}
Let $M$ be a finitely generated graded $S$-module. The following are equivalent.
\begin{enumerate}
    \item $M$ has finite length.
    \item $\operatorname{Supp}_S(M)\subseteq\{\mf\}$.
    \item $[M]_d=0$ for all $d\gg0$.
    \item the associated sheaf $\widetilde M$ is the zero sheaf on $\operatorname{Proj}(S)$.
\end{enumerate}
\end{lemma}

We now adapt the notions of exactness of complexes and strong Tor-independence to the graded setting, up to finite length.

\begin{definition}\label{def:almost-exact}
We say that a cochain complex (respectively, chain complex) of $S$-modules is \emph{almost exact} if all of its cohomology (respectively, homology) modules are of finite length.
\end{definition}

\begin{definition}\label{def:strongly-almost-tor-independent}
    A family of homogeneous ideals $P_1,\ldots,P_k$ in $S$ is called
    \emph{strongly almost Tor-independent} if
    \[
    \ell\!\left({\Tor}_q^S(S/K_A,S/K_B)\right)<\infty
    \]
    for every $q>0$ and all disjoint nonempty subsets $A,B\subseteq[k]$. 
\end{definition}

\subsection{Approximation systems}

We recall the method of Derksen--Sidman
\cite{derksensidman2004}, which is a powerful tool in tackling ideals constructed in combinatorial ways. All modules below are finitely generated and graded over $S$, and all maps have degree zero.

\begin{definition}[{\cite[Definition~3.1]{derksensidman2004}}]
\label{def:approximation-system}
An \emph{approximation} of $M$ is a graded module $M'$ together with a surjection $f:M\rightarrow M'$ and a proper homogeneous ideal $Q$ satisfying $Q\ker(f)=0$.
Approximations $f_i:M\rightarrow M_i$, with annihilating ideals $Q_i$ for $1\leq i\leq s$, form an \emph{approximation system of degree $t$} if
\[
\mf^t\subseteq\sum_{i=1}^s Q_i.
\]
\end{definition}

\begin{proposition}[{\cite[Corollary~3.6]{derksensidman2004}}]
\label{prop:approximation-regularity}
Let $a\in\mathbb Z$. Suppose that $M$ is generated in degrees at most $a$ and has an approximation system $M_1,\ldots,M_s$ of degree one. If $\reg(M_i)\leq a-1$ for every $i$, then $\reg(M)\leq a$.
\end{proposition}

\section{Distributivity of ideal lattices}\label{sec:distributivity}
Let $R$ be a ring. The set of ideals of $R$ forms a lattice $\mathcal{L}(R)$ under the operations of intersection and sum. Throughout this section, we fix a family of ideals $P_1,\ldots,P_k$ in $R$. Denote by $\mathcal{L}(P_1,\ldots,P_k)$ the sublattice of $\mathcal{L}(R)$ generated by $P_1,\ldots,P_k$. 

Inside the lattice $\mathcal{L}(P_1,\ldots,P_k)$, every ideal $Q$ is expressed in terms of the $P_i$ by finitely many applications of sums and intersections. Such expressions can be difficult to handle in general. 
If $\mathcal L(P_1,\ldots,P_k)$ is distributive, every such expression admits two useful forms. Repeated application of \eqref{eq:distributive-law-meet} expresses $Q$ as a sum of intersections:
\[
Q=\sum_{i=1}^s \left(\bigcap_{j\in A_i} P_j\right), 
\qquad s\ge 1, A_1,\ldots,A_s\subseteq [k]. 
\tag{$\ast$}
\label{eq:sum-of-intersections-expression}
\]
Dually, repeated application of \eqref{eq:distributive-law-join} expresses $Q$ as an intersection of sums:
\[
Q=\bigcap_{i=1}^t \left(\sum_{j\in B_i} P_j\right),
\qquad t\ge 1, B_1,\ldots,B_t\subseteq [k].
\tag{$\ast\ast$}
\label{eq:intersection-of-sums-expression}
\]

In this section, we study the consequences of distributivity for the exactness of the $c$-fold sum and intersection complexes of $P_1,\ldots,P_k$, which we construct below. We also give a useful sufficient condition for distributivity in terms of strong Tor-independence. Under this condition, one can compute a generating set for every ideal in $\mathcal{L}(P_1,\ldots,P_k)$ in terms of the generators of $P_1,\ldots,P_k$.

\subsection{The $c$-fold sum and intersection complexes}
For nonempty $A\subseteq[k]$, write $I_A=\bigcap_{i\in A}P_i$ and $K_A=\sum_{i\in A}P_i$.
Fix $1\leq c\leq k$. Recall that $I_{k,c}=\bigcap_{|A|=c}K_A$ and $K_{k,k-c+1}=\sum_{|A|=c}I_A$, where $A$ ranges over subsets of $[k]$.
% The reversed index ensures that each intersection involves exactly $c$ ideals. 
We introduce the \(c\)-fold sum complex \(\mathbb{S}_{k,c}^\bullet\) and the \(c\)-fold intersection complex \(\mathbb{I}^{k,c}_\bullet\) associated to \(P_1,\ldots,P_k\). These complexes provide tools for studying \(I_{k,c}\) and \(K_{k,k-c+1}\).

\begin{construction}[$c$-fold sum complex]\label{constr:fold-sum}
We first construct a complex $T_{k,c}^\bullet$, which will be the positive-homological-degree part of the desired complex $\mathbb S_{k,c}^\bullet$. In order for an inductive treatment, $T_{k,c}^\bullet$ is constructed together with the following chain maps simultaneously
\[
\psi_{k,c}^\bullet\colon T_{k,c-1}^\bullet\rightarrow T_{k,c}^\bullet.
\]
The construction proceeds by induction on $k$. For a fixed $k$, we will build $T_{k,c}^\bullet$ for every $0\le c\le k$ and $\psi_{k,c}^\bullet$ for every $1\le c\le k$. When $k=1$, necessarily $c\le 1$, we define $T_{1,0}^\bullet$ (respectively $T_{1,1}^\bullet$) as the cochain complex consisting of $R$ (respectively $R/P_1$) in cohomological degree $1$ and zero elsewhere. In this case the chain map $\psi_{1,1}^\bullet$ consists of the natural quotient map in cohomological degree $1$ and zero maps in other degrees. For $c>k$, as a convention we set $T_{k,c}^\bullet$ and $\psi_{k,c}^\bullet$ to be zero. For every $k\geq 1$, we define $T_{k,0}^\bullet$ to be the
complex consisting of $R$ in cohomological degree one and zero elsewhere.

For the inductive step, we assume the complexes $T^\bullet$ and cochain maps $\psi^{\bullet}$ have been constructed for any family of $k-1$ ideals and every $c$. 
For a $R$-module complex $T^\bullet$, write $\overline{T}^\bullet\assign T^\bullet\otimes_R R/P_k$ and similarly for a cochain map $\psi^\bullet$ over $R$, we write $\overline{\psi}^\bullet\assign\psi^\bullet \otimes_R R/P_k$.
For $1\leq c\leq k$, let $\theta_{k-1,c}^\bullet\colon T_{k-1,c}^\bullet\rightarrow\overline T_{k-1,c}^\bullet$ be the natural quotient map and set
\[
\begin{aligned}
\phi_{k-1,c}^\bullet \colon T_{k-1,c}^\bullet \oplus\overline T_{k-1,c-1}^\bullet
 \rightarrow\overline T_{k-1,c}^\bullet,\\
(x,y)\mapsto -\theta_{k-1,c}(x)+\overline\psi_{k-1,c}(y).
\end{aligned} 
\]
Define $T_{k,c}^\bullet=\Cone(\phi_{k-1,c})^\bullet[-1]$, the mapping cone of $\phi_{k-1,c}$ shifted by homological degree $-1$.
Its terms are inductively given by 
\begin{align}\label{eq:terms-of-T}
T_{k,c}^p&=T_{k-1,c}^p\oplus\overline T_{k-1,c-1}^p\oplus y_c\overline T_{k-1,c}^{p-1},
\end{align}
where $y_c$ is a formal variable.
Or they can be directly described as
% as of terms of $T_{k,c}^\bullet$ (\ref{eq:terms-of-T}) together with an inductive argument gives an explicit expression of each term
\begin{align*}
T_{k,c}^p=&
\bigoplus_{\substack{A\subseteq[k]\\ |A|=c+p-1}}
(R/K_A)\otimes_{\KK}\Sym_\KK^{p-1}(\KK y_1\oplus\cdots\oplus \KK y_c)\\
\cong &
\bigoplus_{\substack{A\subseteq[k]\\ |A|=c+p-1}}
(R/K_A)^{\oplus\binom{c+p-2}{p-1}},
\end{align*}
where $y_1,\cdots,y_c$ are formal variables.
The differential maps for $T_{k,c}^\bullet$ are described according to the mapping cone construction as 
\begin{align*}
    d_{k,c}:T_{k,c}^p=&T_{k-1,c}^p\oplus\overline T_{k-1,c-1}^p\oplus y_c\overline T_{k-1,c}^{p-1} \rightarrow
    T_{k,c}^{p+1}=T_{k-1,c}^{p+1}\oplus\overline T_{k-1,c-1}^{p+1}\oplus y_c\overline T_{k-1,c}^p \\
    &(u,v,y_cw)\mapsto\big(d_{k-1,c}u,\overline{d}_{k-1,c-1}v,y_c(\phi_{k-1,c}(u,v)-\overline{d}_{k-1,c}w)\big).
\end{align*}

Now we construct the cochain map $\psi_{k,c}^\bullet: T_{k,c-1}^\bullet \rightarrow T_{k,c}^\bullet$ for $1\le c \le k$. For $c=1$, $\psi_{k,1}^\bullet\colon T_{k,0}^\bullet \rightarrow T_{k,1}^\bullet$ is defined by
\begin{align*}
\psi_{k,1}^1\colon R\rightarrow & T_{k,1}^1=\bigoplus_{|A|=c}R/K_A,\\
x\mapsto & (x+K_A)_{|A|=c}.
\end{align*}
% is the diagonal map.
The identity $d_{k,1}^1\psi_{k,1}^1=0$
follows directly from the inductive definition of the differential, since
\[
\theta_{k-1,1}\psi_{k-1,1}^1(x)
=\overline{\psi}_{k-1,1}^1(x+P_k).
\]
Thus $\psi_{k,1}^\bullet$ is a chain map.
For $2\le c \le k$ we have already seen that 
\begin{align*}
T_{k,c-1}^p=& T_{k-1,c-1}^p\oplus \overline{T}_{k-1,c-2}^p\oplus \overline{T}_{k-1,c-1}^{p-1},\\
T_{k,c}^p=& T_{k-1,c}^p\oplus \overline{T}_{k-1,c-1}^p\oplus \overline{T}_{k-1,c}^{p-1}.
\end{align*}
Meanwhile, the cochain maps $\psi_{k-1,c}^p,\psi_{k-1,c-1}^p,\overline\psi_{k-1,c}^{p-1}$ are constructed during induction procedure. Thus we define
\[
\psi_{k,c}^p\assign \psi_{k-1,c}^p\oplus\overline\psi_{k-1,c-1}^p
\oplus\overline\psi_{k-1,c}^{p-1}.
\]
For $\psi_{k,c}^\bullet$ to be a chain map, it requires to verify 
\[
d_{k,c}^p\psi_{k,c}^p
=\psi_{k,c}^{p+1}d_{k,c-1}^p.
\]
% With these maps written in the form of matrices that they are inductively defined, it
which amounts to prove the following three equalities: 
\begin{align*}
d_{k-1,c}\psi_{k-1,c} &=\psi_{k-1,c}d_{k-1,c-1},\\
\overline d_{k-1,c-1}\overline\psi_{k-1,c-1}
&=\overline\psi_{k-1,c-1}\overline d_{k-1,c-2},\\
\theta_{k-1,c}\psi_{k-1,c}
&=\overline\psi_{k-1,c}\theta_{k-1,c-1}.
\end{align*}
The first two follows from induction hypothesis for $k-1$, while the last one follows from the naturality of quotient maps. This completes the inductive construction for both $T_{k,c}^\bullet$ and $\psi_{k,c}^\bullet$ for every $1\le c\le k$.

Now we finish the construction of $\mathbb S_{k,c}^\bullet$ by splicing to $T_{k,c}^\bullet$ in cohomological degree zero the following map
\begin{align*}
\epsilon : R/I_{k,c}& \rightarrow T_{k,c}^1=\bigoplus_{|A|=c}R/K_A \\
u+I_{k,c}& \mapsto(u+K_A)_{|A|=c}.
\end{align*}
{To guarantee that $\mathbb S_{k,c}^\bullet$ is a complex, it is neccessary to verify that $d_{k,c}^1\circ \epsilon=0$.}
{
To do this, we need an explicit formula of 
\[
d^1_{k,c}:T_{k,c}^1=\bigoplus_{|A|=c}R/K_A \longrightarrow
T_{k,c}^2=\bigoplus_{\substack{|A|=c+1\\1\le j \le c}}(R/K_A)\otimes_\KK \KK y_j.
\]
For a nonempty subset $A\subseteq[k]$, write $1_A$ for the
canonical generator of $R/K_A$.
For $c\ge 2$ and $A=\{a_1<\cdots<a_{c-1}\}$,
the inductive definition of $\psi$ gives
\[
\psi_{k,c}^1(1_A)=\sum_{b<a_1}1_{\{b\}\cup A}.
\]
Now we are ready to show
\begin{lemma}\label{lem:expr-d1}
The first differential is given by
    \[ d_{k,c}^1(1_A)=\sum_{b:b<a_1}\sum_{j=1}^{c}1_{b\cup A}\otimes y_j-\sum_{j=1}^{c}\sum_{b:a_{j}<b<a_{j+1}}1_{b\cup A}\otimes y_j \]
Here we denote $a_{c+1}=k+1$ for convenience.
\end{lemma}
\begin{proof}
    We prove by induction on $c$ and $k$. When $c=1$, let $A=\{ a \}$, then
    \[ d_{k,1}^1(1_{a})= \sum_{b:b<a}1_{b,a}-\sum_{b:b>a}1_{a,b} \]
    is the classical Koszul differential;
    when $k=c$, $d_{k,k}^1=0$.
    Suppose the lemma holds for all $c',k'$ with $c'<c$ or $k'<k$.
    If $k\notin A$, then the inductive definition of $d_{k,c}^{p}$ shows $d_{k,c}^1(1_A)= d_{k-1,c}^1(1_A)-1_{A\cup k}\otimes y_c$. Applying induction hypothesis to $d_{k-1,c}$ yields the desired formula for $d_{k,c}^1$.
    If $k\in A$, put $A'=A\setminus\{k\}$.
    Under the natural isomorphism $(R/K_{A'})\otimes_R R/P_k\cong R/K_A$, we have $1_{A'}\otimes 1_k=1_A$.
    By the inductive definition of the differential,
    \begin{align*}
    d_{k,c}^1(1_A)
    =& \overline{d}_{k-1,c-1}^1(1_{A'}\otimes 1_k)
    +\overline{\psi}_{k-1,c}^1(1_{A'}\otimes 1_k)\otimes y_c\\
    =& d_{k-1,c-1}^1(1_{A'})1_k
    +\psi_{k-1,c}^1(1_{A'})1_k\otimes y_c.
    \end{align*}
    The desired formula follows from the induction hypothesis for $d_{k-1,c-1}^1$ and the formula for $\psi_{k-1,c}^1$ after reduction modulo $P_k$.
\end{proof}
\begin{lemma}
    $d_{k,c}^1(1_A:\forall A\subset [k],|A|=c)=0,$
    or equivalently,
    $ d_{k,c}^1\circ \epsilon =0 $. 
\end{lemma}
\begin{proof}
For a set $B=\{b_1<\cdots<b_{c+1}\}\subset [k]$,
the contribution to the coefficients of the term $1_B\otimes y_j$ in $\sum_{|A|=c}d_{k,c}^1(1_A)$
can only come from the image of $1_{B\backslash \{b_1\}}$ and $1_{B\backslash \{b_{j+1}\}}$.
By Lemma~\ref{lem:expr-d1}, the contributions are $+1$ and $-1$ respectively, so $d_{k,c}^1\circ \epsilon=0$.
\end{proof}
}
In conclusion, $\mathbb S_{k,c}^\bullet$ is a cochain complex concentrated in cohomological degrees $0,\ldots,k-c+1$,
which takes the form
\[
\resizebox{\linewidth}{!}{$\displaystyle
0\rightarrow \frac{R}{I_{k,c}}
\xrightarrow{\epsilon}
\bigoplus_{\substack{A\subseteq[k]\\|A|=c}} \frac{R}{K_A}
\rightarrow\cdots\rightarrow
\bigoplus_{\substack{A\subseteq[k]\\|A|=c+p-1}}
(\frac{R}{K_A})^{\oplus\binom{c+p-2}{p-1}}
\rightarrow\cdots\rightarrow
(\frac{R}{K_{[k]}})^{\oplus\binom{k-1}{k-c}}
\rightarrow 0.
$}
\]
\end{construction}

\begin{construction}[$c$-fold intersection complex]\label{constr:fold-intersection}
The construction of the $c$-fold intersection complex $\mathbb{I}^{k,c}_\bullet$ is dual to that of $\mathbb{S}_{k,c}^\bullet$. We therefore give only the defining data and omit the analogous verifications.

We first construct a complex $U^{k,c}_\bullet$, which is the positive part of $\mathbb I^{k,c}_\bullet$.
The construction of $U^{k,c}_\bullet$ and chain maps $\psi^{k,c}_\bullet\colon U^{k,c}_\bullet\rightarrow U^{k,c-1}_\bullet$ proceeds by induction on $k$.
For a fixed $k$, we construct $U^{k,c}_\bullet$ for every $0\leq c\leq k$ and $\psi^{k,c}_\bullet$ for every $1\leq c\leq k$. For every $k\geq1$, we set $U^{k,0}_\bullet=0$.
When $k=1$, we define $U^{1,1}_\bullet$ to be the chain complex consisting of $R/P_1$ in homological degree one and zero elsewhere. The chain map $\psi^{1,1}_\bullet$ is therefore the zero map. For $c>k$, we set $U^{k,c}_\bullet$ and $\psi^{k,c}_\bullet$ to be zero.

For the inductive step, assume that the complexes $U_\bullet$ and chain maps $\psi_\bullet$ have been constructed for any family of $k-1$ ideals and every admissible $c$.
Write $\underline U^{k-1,c}_\bullet$ for the complex $U^{k-1,c}_\bullet$ associated to $P_1\cap P_k,\ldots,P_{k-1}\cap P_k$ for $c\geq1$, and $\underline\psi^{k-1,c}_\bullet$ for the corresponding chain map for $c\geq2$.
By convention, $\underline U^{k-1,0}_\bullet$ consists of $R/P_k$ in homological degree one and zero elsewhere, and $\underline\psi^{k-1,1}_\bullet$ is the sum of the natural quotient maps
\[
\underline\psi^{k-1,1}_1\colon
\bigoplus_{i=1}^{k-1}R/(P_i\cap P_k)\rightarrow R/P_k
\]
in homological degree one and zero elsewhere.
For $1\leq c\leq k$, let $\pi_{k-1,c}\colon\underline U^{k-1,c}_\bullet\rightarrow U^{k-1,c}_\bullet$ be induced by the quotients $R/(I_A\cap P_k)\rightarrow R/I_A$ and set
\[
\begin{aligned}
\lambda_{k-1,c}\colon\underline U^{k-1,c}_\bullet
 &\rightarrow U^{k-1,c}_\bullet\oplus\underline U^{k-1,c-1}_\bullet,\\
z&\mapsto(-\pi_{k-1,c}(z),\underline\psi^{k-1,c}(z)).
\end{aligned}
\]
Define $U^{k,c}_\bullet=\Cone(\lambda_{k-1,c})_\bullet$, the mapping cone of $\lambda_{k-1,c}$.
Its terms are explicitly given by
\begin{align}\label{eq:terms-of-U}
U^{k,c}_p&=U^{k-1,c}_p\oplus\underline U^{k-1,c-1}_p\oplus y_c\underline U^{k-1,c}_{p-1},
\end{align}
where $y_c$ is a formal variable.
The differential map is given by
\begin{aligned*}
\partial^{k,c}_p\colon U^{k,c}_p=
U^{k-1,c}_p\oplus\underline U^{k-1,c-1}_p\oplus y_c\underline U^{k-1,c}_{p-1}
\rightarrow
U^{k,c}_{p-1}=U^{k-1,c}_{p-1}\oplus\underline U^{k-1,c-1}_{p-1}\oplus y_c\underline U^{k-1,c}_{p-2},\\
(u,v,y_cw)\mapsto
\left(\partial^{k-1,c}u-\pi_{k-1,c}(w),
\underline\partial^{k-1,c-1}v+\underline\psi^{k-1,c}(w),
-y_c\underline\partial^{k-1,c}w
\right).
\end{aligned*}
Equivalently, for $p\geq1$, the terms in \eqref{eq:terms-of-U} are given by
\begin{align*}
U^{k,c}_p
&=\bigoplus_{\substack{A\subseteq[k]\\|A|=c+p-1}}
(R/I_A)
\otimes_{\KK}
\Sym_{\KK}^{p-1}(\KK y_1\oplus\cdots\oplus \KK y_c) \\
&\cong\bigoplus_{\substack{A\subseteq[k]\\|A|=c+p-1}}
(R/I_A)^{\oplus\binom{c+p-2}{p-1}}.
\end{align*}

We now define the chain map $\psi^{k,c}_\bullet\colon U^{k,c}_\bullet\rightarrow U^{k,c-1}_\bullet$ for $1\leq c\leq k$.
For $c=1$, its degree-one component
\[
\psi^{k,1}_1\colon U^{k,1}_1=\bigoplus_{i=1}^k R/P_i\rightarrow R/R=0
\]
is the sum of the natural quotient maps, and all other components are zero.
For $2\leq c\leq k$, with respect to the direct sum decompositions
\begin{align*}
U^{k,c}_p&=U^{k-1,c}_p\oplus\underline U^{k-1,c-1}_p\oplus\underline U^{k-1,c}_{p-1},\\
U^{k,c-1}_p&=U^{k-1,c-1}_p\oplus\underline U^{k-1,c-2}_p\oplus\underline U^{k-1,c-1}_{p-1},
\end{align*}
we define
\[
\psi^{k,c}_p\assign\psi^{k-1,c}_p\oplus\underline\psi^{k-1,c-1}_p
\oplus\underline\psi^{k-1,c}_{p-1}.
\]

We finish the construction of $\mathbb I^{k,c}_\bullet$ by splicing to $U^{k,c}_\bullet$ in degree zero the map
\[
\epsilon\colon U^{k,c}_1=\bigoplus_{\substack{A\subseteq[k]\\|A|=c}}R/I_A
\rightarrow R/K_{k,k-c+1},\qquad
(u_A+I_A)_{|A|=c}\mapsto\sum_{|A|=c}u_A+K_{k,k-c+1}.
\]
In conclusion, $\mathbb I^{k,c}_\bullet$ is a chain complex concentrated in homological degrees $0,\ldots,k-c+1$ of the form
\[
\resizebox{\linewidth}{!}{$\displaystyle
0\rightarrow (R/I_{[k]})^{\oplus\binom{k-1}{k-c}}
\rightarrow\cdots\rightarrow
\bigoplus_{\substack{A\subseteq[k]\\|A|=c+p-1}}
(R/I_A)^{\oplus\binom{c+p-2}{p-1}}
\rightarrow\cdots\rightarrow
\bigoplus_{\substack{A\subseteq[k]\\|A|=c}}R/I_A
\xrightarrow{\epsilon}R/K_{k,k-c+1}\rightarrow0.
$}
\]
\end{construction}

\begin{remark}\label{rem:ordinary-complexes}
For $c=1$, Constructions~\ref{constr:fold-sum} and~\ref{constr:fold-intersection} recover the sum and intersection complexes, respectively.
Write $\mathbb S^\bullet=\mathbb S_{k,1}^\bullet$ and $\mathbb I_\bullet=\mathbb I^{k,1}_\bullet$.
For $1\leq p\leq k$, their terms are
\[
\mathbb S^p=\bigoplus_{|A|=p}R/K_A,\qquad
\mathbb I_p=\bigoplus_{|A|=p}R/I_A.
\]
The sum and intersection complexes are quotients of the Koszul cochain complex $K(1^k)^\bullet$ and the Koszul chain complex $K(1^k)_\bullet$, respectively, where $1^k=(1,\ldots,1)\in R^k$.
Their differentials are induced by the corresponding Koszul differentials.
\end{remark}

\begin{example}\label{ex:fold-four-two}
Let $k=4$ and $c=2$. The $2$-fold sum complex is
\[
0\rightarrow \frac{R}{I_{4,2}}
\rightarrow\bigoplus_{|A|=2}\frac{R}{K_A}
\rightarrow\bigoplus_{|A|=3}\left(\frac{R}{K_A}\right)^{\oplus 2}
\rightarrow\left(\frac{R}{K_{[4]}}\right)^{\oplus 3}
\rightarrow 0.
\]
It has the same initial term as the sum complex of the six pairwise sums $P_i+P_j$ with $i<j$, but is shorter, of length $3$ instead of $6$.

The $2$-fold intersection complex is
\[
0\rightarrow\left(\frac{R}{I_{[4]}}\right)^{\oplus 3}
\rightarrow\bigoplus_{|A|=3}\left(\frac{R}{I_A}\right)^{\oplus 2}
\rightarrow\bigoplus_{|A|=2}\frac{R}{I_A}
\rightarrow\frac{R}{K_{4,3}}\rightarrow 0.
\]
Similarly, this is shorter than the intersection complex of the six pairwise intersections $P_i\cap P_j$ with $i<j$.
\end{example}

\subsection{Exactness under distributivity}
\label{subsec:ideal-lattice}
\begin{theorem}\label{thm:fold-exact}
Let $P_1,\ldots,P_k$ be ideals of a commutative ring $R$ generating a distributive lattice, or more generally, contained in a distributive lattice.
For every $1\leq c\leq k$, the $c$-fold sum complex $\mathbb S_{k,c}^\bullet$ and the $c$-fold intersection complex $\mathbb I^{k,c}_\bullet$ are exact.
\end{theorem}

\begin{proof}
We argue by induction on $k$. For $c=k$, by construction both complexes are two-term complexes with an isomorphism.
This includes $k=1$. Suppose $1\le c<k$ and assume the assertions for $k-1$ ideals.
Recall from Constructions~\ref{constr:fold-sum} and~\ref{constr:fold-intersection} that $T_{k,c}$ and $U^{k,c}$ are naïve truncations of $\mathbb S_{k,c}^\bullet$ and $\mathbb I^{k,c}_\bullet$ respectively, obtained by omitting the degree-$0$ terms.

\begin{itemize}
\item \emph{Exactness of $\mathbb{S}_{k,c}^\bullet$.}
The mapping cone construction of $T_{k,c}$ in Construction~\ref{constr:fold-sum} gives a short exact sequence of cochain complexes
\begin{align}\label{eq:ses-T}
0\rightarrow\overline T_{k-1,c}^\bullet[-1]\rightarrow T_{k,c}^\bullet
\rightarrow T_{k-1,c}^\bullet\oplus\overline T_{k-1,c-1}^\bullet\rightarrow0.
\end{align}
For $j\in\{c-1,c\}$ with $j>0$, the complex $\overline T_{k-1,j}^\bullet$ is the positive truncation of the $j$-fold sum complex of $P_i+P_k$, $1\leq i<k$.
By distributivity,
\[
\bigcap_{\substack{A\subseteq[k-1]\\|A|=j}}(K_A+P_k)
=I_{k-1,j}+P_k.
\]
Both families $P_1,\ldots,P_k$ and $P_1+P_k,\ldots,P_{k-1}+P_k$ generate distributive lattices. By induction hypothesis, as the positive truncations for their $c$-fold truncations, $T_{k-1,c}^\bullet$ and $\overline T_{k-1,j}^\bullet$ have nonzero cohomology only in cohomological degree one:
\begin{align*}
H^1(T_{k-1,c}^\bullet)& \cong R/I_{k-1,c},\\
H^1(\overline T_{k-1,j}^\bullet) & \cong R/(I_{k-1,j}+P_k).
\end{align*}
For $j=0$, the second isomorphism holds with $I_{k-1,0}=0$, since $\overline T_{k-1,0}$ consists of $R/P_k$ in cohomological degree one.

Put $Q_1=I_{k-1,c}$ and $Q_2=I_{k-1,c-1}+P_k$.
Note that we have $Q_1+Q_2=I_{k-1,c}+P_k$ and $Q_1\cap Q_2=I_{k,c}$.
The long exact sequence induced from (\ref{eq:ses-T}) yields $H^p(T_{k,c}^\bullet)=0$ for $p\geq3$ and
\[
\qquad\qquad
0\rightarrow H^1(T_{k,c^\bullet})\rightarrow R/Q_1\oplus R/Q_2
\xrightarrow{\rho}R/(Q_1+Q_2)\rightarrow H^2(T_{k,c}^\bullet)\rightarrow0.
\]
The map $\rho$ sends $(u,v)$ to $u-v$ modulo $Q_1+Q_2$.
Consequently,
\begin{align*}
H^1(T_{k,c}^\bullet)&\cong\ker(\rho)\cong R/(Q_1\cap Q_2)=R/I_{k,c},\\
H^2(T_{k,c}^\bullet)&\cong\Coker(\rho)=0.
\end{align*}
Consequently, splicing $R/I_{k,c}$ to $T_{k,c}^\bullet$ in degree zero yields the exact complex $\mathbb{S}_{k,c}^\bullet$.

\item \emph{Exactness of $\mathbb{I}^{k,c}_\bullet$.}
The proof for the $c$-fold intersection complexes are essentially dual to that for sum complexes.
The mapping cone construction of $U^{k,c}$ in Construction~\ref{constr:fold-intersection} gives a short exact sequence of chain complexes
\begin{align}\label{eq:ses-U}
0\rightarrow U^{k-1,c}_\bullet\oplus\underline U^{k-1,c-1}_\bullet
\rightarrow U^{k,c}_\bullet\rightarrow\underline U^{k-1,c}_\bullet[1]\rightarrow0.
\end{align}
For $j\in\{c-1,c\}$ with $j>0$, the complex $\underline U^{k-1,j}$ is the positive truncation of the $j$-fold intersection complex of $P_i\cap P_k$, $1\leq i<k$.
By distributivity,
\[
\sum_{\substack{A\subseteq[k-1]\\|A|=j}}(I_A\cap P_k)
=K_{k-1,k-j}\cap P_k.
\]
By the induction hypothesis, $U^{k-1,c}$ and $\underline U^{k-1,j}$ have vanishing homology outside degree one with
\begin{align*}
H_1(U^{k-1,c}_\bullet)&\cong R/K_{k-1,k-c},\\
H_1(\underline U^{k-1,j}_\bullet)&\cong R/(K_{k-1,k-j}\cap P_k).
\end{align*}
For $j=0$, the second formula holds with $K_{k-1,k}=R$, since $\underline U^{k-1,0}_\bullet$ consists of $R/P_k$ in degree one.

Put $Q_1=K_{k-1,k-c}$ and $Q_2=K_{k-1,k-c+1}\cap P_k$.
One directly verifies that $Q_1\cap Q_2=K_{k-1,k-c}\cap P_k$ and $Q_1+Q_2=K_{k,k-c+1}$.
The long exact sequence induced from (\ref{eq:ses-U}) yields $H_p(U^{k,c}_\bullet)=0$ for $p\geq3$ and
\[
\qquad \qquad
0\rightarrow H_2(U^{k,c}_\bullet)\rightarrow R/(Q_1\cap Q_2)
\xrightarrow{\delta}R/Q_1\oplus R/Q_2\rightarrow H_1(U^{k,c}_\bullet)\rightarrow0.
\]
The map $\delta$ sends $u$ to $(u+Q_1,-u+Q_2)$.
From this we read
\begin{align*}
H_2(U^{k,c}_\bullet)&\cong\ker(\delta)=0,\\
H_1(U^{k,c}_\bullet)&\cong\Coker(\delta)\cong R/(Q_1+Q_2)=R/K_{k,k-c+1}.
\end{align*}
Finally, splicing $R/K_{k,k-c+1}$ to $U^{k,c}_\bullet$ in degree zero gives the exact complex $\mathbb{I}^{k,c}_\bullet$.
\end{itemize}
\end{proof}

Suppose that $P_1,\ldots,P_k$ generate a distributive lattice and let $1\leq c\leq k$.
Theorem~\ref{thm:fold-exact} yields a right resolution of
$R/I_{k,c}$ by direct sums of the cyclic modules $R/K_A$
and a left resolution of $R/K_{k,k-c+1}$ by direct sums of
the cyclic modules $R/I_A$.

\subsection{Strong Tor-independence and distributivity}
\label{subsec:distributivity-condition}

The following lemma shows that the exactness of a bounded complex is preserved under tensoring with a module, if certain Tor modules vanish.

\begin{lemma}\label{lem:tensor-exact-complex}
Let
\[
E^\bullet:\quad 0\rightarrow A^0\xrightarrow{d^0}A^1
\xrightarrow{d^1}\cdots\xrightarrow{d^{m-1}}A^m\rightarrow0
\]
be an exact complex of $R$-modules, and let $M$ be an $R$-module. Suppose that ${\Tor}_q^R(M,A^p)=0$ for $q>0$ and $1\leq p\leq m$. Then $M\otimes_R E^\bullet$ is exact, and ${\Tor}_q^R(M,A^0)=0$ for every $q>0$.
\end{lemma}

\begin{proof}
If $m=0$, then $A^0=0$, and both conclusions follow immediately. Assume $m\geq1$. Write $B^p=\operatorname{im}(d^p)$ for $0\leq p\leq m-1$. Since $E^\bullet$ is exact, $A^0\cong B^0$ and $B^{m-1}\cong A^m$.

We first prove by descending induction that ${\Tor}_q^R(M,B^p)=0$ for every $q>0$. Since $B^{m-1}\cong A^m$, the assertion holds for $B^{m-1}$.

Suppose that it holds for $B^p$, where $1\leq p\leq m-1$. Consider the short exact sequence
\[
0\rightarrow B^{p-1}\rightarrow A^p\rightarrow B^p\rightarrow0.
\]
Its long exact sequence of Tor, together with the assumption on $A^p$, shows that ${\Tor}_q^R(M,B^{p-1})=0$ for every $q>0$. Since $A^0\cong B^0$, the same conclusion holds for $A^0$.

For each $1\leq p\leq m-1$, tensoring the preceding short exact sequence with $M$ therefore gives
\[
0\rightarrow M\otimes_R B^{p-1}\rightarrow M\otimes_R A^p
\rightarrow M\otimes_R B^p\rightarrow0.
\]
At the two ends, we have the isomorphisms
\begin{align*}
M\otimes_R A^0 \xrightarrow{\cong} M\otimes_R B^0,\\
M\otimes_R B^{m-1} \xrightarrow{\cong} M\otimes_R A^m. 
\end{align*}

The short exact sequences and isomorphisms above splice together to show that $M\otimes_R E^\bullet$ is exact.
\end{proof}

We now show that strong Tor-independence implies
Tor-independence of any two ideals belonging to the
sublattices generated by disjoint subfamilies, as well as
distributivity of the lattice generated by the entire family.

\begin{theorem}\label{thm:strong-tor-lattice}
Let $P_1,\ldots,P_k$ be a strongly Tor-independent family of ideals of $R$.
For each nonempty $A\subseteq[k]$, let $\mathcal L_A$ denote the lattice generated by $\{P_i:i\in A\}$.
Then the following hold.
\begin{enumerate}
\item If $A,B\subseteq[k]$ are disjoint and nonempty,
    and $Q\in\mathcal{L}_A$, $T\in\mathcal{L}_B$, then
    \[
    {\Tor}_q^R(R/Q,R/T)=0
    \qquad(q>0).
    \]
    \item The lattice $\mathcal{L}_{[k]}$ is distributive.
\end{enumerate}
\end{theorem}

\begin{proof}
We prove both assertions by induction on $k$.
For $k=1$, assertion (1) is vacuous and $\mathcal L_{[1]}=\{P_1\}$ is distributive.
Suppose $k\geq2$ and that both assertions hold for every strongly Tor-independent family with fewer than $k$ members.

\begin{enumerate}
\item Let $A,B\subseteq[k]$ be disjoint and nonempty, and choose $Q\in\mathcal L_A$ and $T\in\mathcal L_B$.
Both subfamilies are strongly Tor-independent and have fewer than $k$ members.
By induction, $\mathcal L_A$ and $\mathcal L_B$ are distributive, so we may write
    \[
    Q=\bigcap_{\alpha=1}^s(K_{A_\alpha}),
    \qquad
    T=\bigcap_{\beta=1}^t(K_{B_\beta}),
    \]
    where $\varnothing\ne A_\alpha\subseteq A$ and $\varnothing\ne B_\beta\subseteq B$.

Since $K_{A_1},\ldots,K_{A_s}$ belong to $\mathcal L_A$, Theorem~\ref{thm:fold-exact} with $c=1$ gives the exact sum complex
    \[
    0\rightarrow R/Q
    \rightarrow\bigoplus_\alpha R/(K_{A_\alpha})
    \rightarrow\bigoplus_{\alpha<\alpha'}
    R/(K_{A_\alpha\cup A_{\alpha'}})
    \rightarrow\cdots\rightarrow0.
    \]
    Every term except the first is a direct sum of modules $R/(K_C)$ with $\varnothing\ne C\subseteq A$. For every nonempty $D\subseteq B$, the sets $C$ and $D$ are disjoint, so
    Lemma~\ref{lem:strong-tor-criterion} gives
    \[
    {\Tor}_q^R(R/K_C,R/K_D)=0
    \qquad(q>0).
    \]
    Applying Lemma~\ref{lem:tensor-exact-complex} with $M=R/K_D$, we obtain
    \[
    {\Tor}_q^R(R/Q,R/K_D)=0
    \qquad(q>0).
    \]

Similarly, the sum complex of $K_{B_1},\ldots,K_{B_t}$ is exact by Theorem~\ref{thm:fold-exact} with $c=1$.
Its initial term is $R/T$, and each positive term is a direct sum of modules $R/K_D$ with $\varnothing\ne D\subseteq B$.
Applying Lemma~\ref{lem:tensor-exact-complex} again, now with $M=R/Q$, gives
\[
{\Tor}_q^R(R/Q,R/T)=0\qquad(q>0).
\]

\item By induction, $\mathcal L_{[k-1]}$ is distributive.
For every $Q\in\mathcal L_{[k-1]}$, part (1) applied to $\{k\}$ and $[k-1]$ gives
\[
0={\Tor}_1^R(R/P_k,R/Q)\cong\frac{P_k\cap Q}{P_kQ}.
\]
Thus $P_k\cap Q=P_kQ$ for every $Q\in\mathcal L_{[k-1]}$.
Applying this identity to $Q,T\in\mathcal L_{[k-1]}$ and to their sum, we obtain
\begin{align*}
P_k\cap(Q+T)&=P_k(Q+T)=P_kQ+P_kT\\
&=(P_k\cap Q)+(P_k\cap T).
\end{align*}
This verifies the first condition of Lemma~\ref{lem:jonsson-criterion} for the distributive sublattices $\mathcal L_{[k-1]}$ and $\{P_k\}$ of the modular lattice $\mathcal L(R)$.
The second condition holds automatically since $\{P_k\}$ is a singleton.
Hence the lattice they generate, $\mathcal L_{[k]}$, is distributive.
\end{enumerate}
\end{proof}

As a consequence, we generalize the well-known equality of the product and intersection of two Tor-independent ideals, to the case of strongly Tor-independent families of ideals.
\begin{corollary}\label{cor:strong-tor-intersection-product}
Let $P_1,\ldots,P_k$ be a strongly Tor-independent family of ideals of $R$. Then for every $B\subseteq[k]$,
\[
\bigcap_{i\in B}P_i=\prod_{i\in B}P_i.
\]
\end{corollary}

\begin{proof}
We argue by induction on $|B|$. If $B=\varnothing$, both sides are $R$ by convention, and the singleton case is immediate. For $|B|\geq2$, choose $j\in B$, put $A=B\setminus\{j\}$, and set $Q=\bigcap_{i\in A}P_i$. Theorem~\ref{thm:strong-tor-lattice}(1), applied to $A$ and $\{j\}$, gives ${\Tor}_1^R(R/Q,R/P_j)=0$. The canonical isomorphism
\[
{\Tor}_1^R(R/Q,R/P_j)\cong \frac{Q\cap P_j}{QP_j}
\]
then gives $Q\cap P_j=QP_j$. The induction hypothesis gives $Q=\prod_{i\in A}P_i$, so $Q\cap P_j=\prod_{i\in B}P_i$.
\end{proof}

Now let $\mathcal{L}$ be the lattice generated by a strongly Tor-independent family $P_1,\ldots, P_k$.
Theorem~\ref{thm:strong-tor-lattice} guarantees that $\mathcal{L}$ is distributive. Therefore $Q\in\mathcal{L}$ has a sum-of-intersections expression as in \ref{eq:sum-of-intersections-expression}
\[
Q=\sum_{i=1}^s \left(\bigcap_{j\in A_i} P_j\right), 
\qquad s\ge 1, A_1,\ldots,A_s\subseteq [k].
\]
By the definition of strong Tor-independence, any subfamily of $P_1,\ldots,P_k$ is also strongly Tor-independent. The corollary above thus allows us to replace the intersections with products inside the expression 
\[
Q=\sum_{i=1}^s \left(\prod_{j\in A_i} P_j\right).
\]
Therefore, given a generating set for each of $P_1,\ldots,P_k$ and an explicit lattice expression of $Q$, one can compute its sum-of-intersections expression and obtain a generating set for it.

\section{Lattices generated by linear ideals}
\label{sec:general-linear-ideal-lattices}

Now we use the tools developed in the previous section to study subspace arrangements corresponding to ideals in a lattice generated by linear ideals in a polynomial ring. 
For the rest of the paper, we work with the base ring $S$, the standard graded polynomial ring in $n+1$ variables. 
Let $\ell_1,\ldots,\ell_N\in [S]_1$ be a collection of linear forms, which will be the building blocks of subspace arrangements of interest. The principal ideals $(\ell_1),\ldots,(\ell_N)$ generate a sublattice, denote by $\mathcal{L}_0$, of the lattice of $S$-ideals.%, which we .
We focus on two aspects of ideal $Q$ in $\mathcal{L}_0$: the Hilbert polynomial of $S/Q$ and the Castelnuovo--Mumford regularity of $Q$.

\subsection{Hilbert polynomial formula}\label{subsec:HP-formula}
In general, the lattice $\mathcal{L}_0$ is not distributive, but we will show that $\mathcal{L}_0$ is \emph{almost distributive} under a mild genericity assumption on the linear forms $\ell_1,\ldots,\ell_N$.

We say that a lattice $\mathcal{L}$ of homogeneous ideals of $S$ is \emph{almost distributive} if, for every prime ideal $\mathfrak{p}\ne\mf$, the localized lattice $\{Q_{\mathfrak{p}}:Q\in\mathcal{L}\}$ is distributive. 
We show that almost distributivity implies almost exactness of the $c$-fold sum and intersection complexes.
The case $c=1$ of the sum complex will allow us to derive
a Hilbert polynomial formula.

\begin{proposition}\label{prop:linear-ideal-lattice-distributive}
Assume $\ell_1,\ldots,\ell_N$ are linearly general, i.e., every subfamily of at most $n+1$ forms is linearly independent. Then
\begin{enumerate}
    \item $(\ell_1),\ldots,(\ell_N)$ form a strongly almost Tor-independent family of ideals of $S$ (Definition~\ref{def:strongly-almost-tor-independent}).
    \item $\mathcal{L}_0$ is almost distributive.
    \item For every $Q\in \mathcal{L}_0$, there exists a unique collection of pairwise incomparable subsets $B_1,\ldots,B_t\subseteq [N]$, with $|B_i|\leq n$ for every $i$, giving the irredundant primary decomposition for $Q^{\sat}$
    \[
    Q^{\sat}=\bigcap_{i=1}^{t} (\ell_j:j\in B_i).
    \tag{$\star$}
    \label{eq:saturation-decomp}
    \]
    \item For any $P_1,\ldots,P_k\in\mathcal L_0$, the $c$-fold sum complex $\mathbb{S}_{k,c}(P_1,\ldots,P_k)$ and $c$-fold intersection complexes $\mathbb{I}^{k,c}(P_1,\ldots,P_k)$ are almost exact in the sense of Definition~\ref{def:almost-exact}.
\end{enumerate}
\end{proposition}

\begin{proof}
We first prove (1). Put $K_C=(\ell_j:j\in C)$ for $C\subseteq[N]$ and fix disjoint nonempty subsets $A,B\subseteq[N]$. If $|A\cup B|\leq n+1$, then $(\ell_i)_{i\in A}$ is a regular sequence on both $S$ and $S/K_B$. Thus its Koszul complex resolves $S/K_A$, and the acyclicity remains under tensoring with $S/K_B$. Equivalently, we have
\[
{\Tor}_q^S(S/K_A,S/K_B)\cong H_q(\ell_i:i\in A;S/K_B)=0 \qquad(q>0).
\]
If $|A\cup B|>n+1$, then $K_A+K_B=\mf$. At every prime ideal $\mathfrak p\ne\mf$, at least one of $S/K_A$ and $S/K_B$ localizes to zero. Hence the positive Tor modules have finite length by Lemma~\ref{lem:graded-finite-length}, proving (1).

For (2), let $\mathfrak p\ne\mf$ be a prime ideal of $S$. By (1), localization of Tor and Lemma~\ref{lem:strong-tor-criterion}, the localized principal ideals $(\ell_1)_{\mathfrak p},\ldots,(\ell_N)_{\mathfrak p}$ form a strongly Tor-independent family. Theorem~\ref{thm:strong-tor-lattice}(2) therefore shows that the lattice they generate, which is $\{Q_{\mathfrak p}:Q\in\mathcal{L}_0\}$, is distributive. Thus $\mathcal{L}_0$ is almost distributive by definition.

For (3), fix $Q\in\mathcal{L}_0$ and a lattice expression of $Q$. Formally expanding it as an intersection of sums gives an ideal
\[
Q'=\bigcap_{i=1}^{s}K_{A_i}
\]
for some nonempty subsets $A_1,\ldots,A_s\subseteq[N]$. By (2), the localized lattice is distributive at every prime ideal $\mathfrak p\ne\mf$, so $Q_{\mathfrak p}=Q'_{\mathfrak p}$. It follows that $Q^{\sat}=(Q')^{\sat}$. Since $K_{A_i}$ is saturated if $|A_i|\leq n$ and equals $\mf$ otherwise, we have
\[
Q^{\sat}=\bigcap_{\substack{1\leq i\leq s\\|A_i|\leq n}}K_{A_i}.
\]

For subsets $A,B\subseteq[N]$ with $|A|,|B|\leq n$, the linearly general hypothesis gives $K_A\subseteq K_B$ if and only if $A\subseteq B$. Removing redundant factors from the above intersection therefore gives $Q^{\sat}=\bigcap_{i=1}^t K_{B_i}$, where the $B_i$ are pairwise incomparable and $|B_i|\leq n$. Since the $K_{B_i}$ are prime ideals, they are precisely the minimal primes of $Q^{\sat}$, which are uniquely determined by $Q$. For subsets $A$ and $B$ such that $|A|,|B|\leq n$, $K_A=K_B$ if and only if $A=B$. Thus the collection $B_1,\ldots,B_t$ is uniquely determined by $Q$ as well.

For (4), fix a prime ideal $\mathfrak p\ne\mf$.
By (2), the ideals $(P_1)_{\mathfrak p},\ldots,(P_k)_{\mathfrak p}$ generate a distributive lattice.
Since localization commutes with finite sums, intersections and quotients, the localized complexes are the sum and intersection complexes of localized ideals.
Both are exact by Theorem~\ref{thm:fold-exact}.
Hence the cohomology of the sum complex and the homology of the intersection complex are supported on $\{\mf\}$ and have finite length by Lemma~\ref{lem:graded-finite-length}.
\end{proof}

As an immediate consequence of the proposition above, we obtain the following Hilbert polynomial formula for ideals in $\mathcal{L}_0$.

\begin{corollary}\label{cor:HP-linear-ideal-lattice}
    Assume $\ell_1,\ldots,\ell_N$ are linearly general. For a fixed $Q\in\mathcal{L}_0$, as in \eqref{eq:saturation-decomp}, we write
    \[
    Q^{\sat}=\bigcap_{i=1}^s(\ell_j:j\in B_i),
    \]
    for pairwise incomparable subsets $B_1,\ldots,B_s\subseteq[N]$ with $|B_i|\le n$. For each nonempty $A\subseteq[s]$, put $B_A=\bigcup_{i\in A}B_i$. Then
    \[
    \HP(S/Q)(u)=\sum_{\substack{\varnothing\ne A\subseteq[s]\\ |B_A|\leq n}}
    (-1)^{|A|-1}\binom{u+n-|B_A|}{n-|B_A|}.
    \]
\end{corollary}

\begin{proof}
Since $Q^{\sat}/Q$ has finite length, $\HP(S/Q)=\HP(S/Q^{\sat})$. If $s=0$, then $Q^{\sat}=S$ and both sides of the asserted formula vanish. Assume $s\geq1$ and put $P_i=(\ell_j:j\in B_i)$ for $1\leq i\leq s$, so that $Q^{\sat}=\bigcap_{i=1}^s P_i$. By Proposition~\ref{prop:linear-ideal-lattice-distributive}(4), the sum complex $\mathbb{S}_{k,1}$ for the family of ideals $P_1,\ldots,P_s$ is almost exact. Taking the alternating sum of the Hilbert polynomials of its terms gives
\begin{align}
\HP(S/Q^{\sat})(u)=\sum_{\varnothing\ne A\subseteq[s]}(-1)^{|A|-1}\HP\left(S/\sum_{i\in A}P_i\right)(u).
\label{eq:HP-linear-ideal-lattice}
\end{align}
Since $\sum_{i\in A}P_i=(\ell_j:j\in B_A)$ and the $\ell_j$ are linearly general, we have
\[
\HP\left(S/\sum_{i\in A}P_i\right)(u)=
\begin{cases}
\displaystyle\binom{u+n-|B_A|}{n-|B_A|},& |B_A|\leq n,\\[1ex]
0,& |B_A|\geq n+1.
\end{cases}
\]
Substituting these expressions into \eqref{eq:HP-linear-ideal-lattice} yields the desired formula.
\end{proof}

Inside $\mathcal{L}_0$, the saturated ideals give rise to a class of subspace arrangements in $\PP^n$, with possibly certain incidences among the linear subspaces.  
A saturated ideal $Q\in\mathcal{L}_0$ with disjoint subsets $B_i$'s in the expression \eqref{eq:saturation-decomp} gives a linearly general subspace arrangement, which recover Derksen's Hilbert polynomial formula \cite[Corollary~3.4]{derksen2007Hilbert}. 

\subsection{Castelnuovo--Mumford regularity}
In the remaining part of this section, we assume the linear forms $\ell_1,\ldots,\ell_N$ are general, in the sense that they lie in a suitable Zariski nonempty open subset of $\AA^{N(n+1)}$, the parameter space of all $N$-tuples of linear forms in $S$. Note that having linear general property is a nonempty open condition on the linear forms, thus general linear forms are indeed linearly general. It makes sense to talk about the Castelnuovo--Mumford regularity of ideals in $\mathcal{L}_0$ and its sublattices, since the regularity is constant on a nonempty Zariski open subset of the parameter space. 
To build up some intuition on how the regularity might behave, recall the following result of Conca-Tsakiris. 

\begin{proposition}[{\cite{conca2026Regularity}}]
\label{prop:regularity-decreasing}
    Let $Q$ be a nonzero saturated homogeneous ideal of $S$, and let $L_c$ be an ideal generated by $c$ general linear forms, where $1\leq c\leq n$. Then
    \[
    \reg(Q\cap L_c)\ge \reg(Q\cap L_{c+1}).
    \]
\end{proposition}

Suppose $Q$ is a saturated ideal in $\mathcal{L}_0$ and let $\{i_1,\ldots,i_{n+1}\}$ be a subset of $[N]$ such that the expression of $Q$ by $\ell_i$'s does not involve any of $i_1,\ldots,i_{n+1}$. Then there is an ascending chain of ideals 
\[
Q\cap L_1\subseteq Q\cap L_2 \subseteq \cdots \subseteq
Q\cap L_n\subseteq Q\cap L_{n+1}=Q,
\] 
where the last equality follows from the genericity of $\ell$'s. 
The proposition above successively applied to $Q$ and
\(L_j=(\ell_{i_1},\cdots,\ell_{i_j})\), yields a descending chain of inequalities
\[
\reg(Q\cap L_1)\ge \reg(Q\cap L_{2})\ge \cdots \ge
\reg(Q\cap L_{n+1})=\reg(Q).
\]

It is natural to ask: is it true that $\reg(Q)\geq\reg(T)$ whenever $0\ne Q\subseteq T$ in $\mathcal L_0$? 
However, a counterexample of monomial ideals already provides a negative answer to this question. 

\begin{example}
Let $S=\KK[x_1,x_2,x_3,y_1,y_2,y_3]$ and take the six variables as the linear forms generating $\mathcal L_0$. Put
\begin{align*}
P_0&=(y_1,y_2,y_3), & P_1&=(x_1,y_2,y_3),\\
P_2&=(y_1,x_2,y_3), & P_3&=(y_1,y_2,x_3).
\end{align*}
Let $T=P_1\cap P_2\cap P_3$ and $Q=P_0\cap T$. Thus
\begin{align*}
Q&=(y_1y_2,y_1y_3,y_2y_3,x_1y_1,x_2y_2,x_3y_3),\\
T&=Q+(x_1x_2x_3).
\end{align*}
A direct computation shows that both $Q$ and $T$ have
linear quotients with respect to the displayed order
of their generators. 
Consequently, $\reg(Q)=2$ and $\reg(T)=3$.
\end{example}

In view of this counterexample, we turn to seek  sublattices of $\mathcal{L}_0$ whose minimal elements provide a universal regularity control on all ideals in the sublattice.
Let $A_1,\ldots,A_k$ be nonempty pairwise disjoint subsets of $[N]$ and let $P_i=(\ell_j: j\in A_i)$ for $i=1,\ldots,k$. The intersection $P_1\cap\cdots\cap P_k$ thus defines a general subspace arrangement in $\PP^n$. Let $\mathcal{L}$ be the sublattice of $\mathcal{L}_0$ generated by $P_1,\ldots,P_k$. The minimal element of $\mathcal{L}$ is $P_1\cap\cdots\cap P_k$. We shall see that it has the greatest regularity among all ideals in $\mathcal{L}$.

\begin{theorem}\label{thm:lattice-regularity-comparison}
    For any $Q\in \mathcal{L}$, $\reg(Q)\le \reg(P_1\cap\cdots\cap P_k)$.
\end{theorem}

\begin{proof}
For simplicity, we put $I_B=\bigcap_{i\in B}P_i$ for nonempty $B\subseteq[k]$.
Let $W$ be the set of graded ideals in $S$ such that each ideal $Q'$ in $W$ satisfies (1) $Q'\subseteq Q$, (2) $Q'^{\sat}=Q^{\sat}$ and (3) $Q'$ can be expressed as $\sum_{i=1}^{r}I_{B'_i}$ for some $r\geq1$ and nonempty subsets $B'_1,\ldots,B'_r\subseteq[k]$. By Proposition~\ref{prop:linear-ideal-lattice-distributive}(2), $\mathcal{L}$ as a sublattice of $\mathcal{L}_0$ is almost distributive. Thus formally expanding the intersection over sums gives an ideal in $W$, and $W$ is nonempty.

In $W$ choose $Q_1$ together with an expression $Q_1=\sum_{i=1}^s I_{B_i}$ such that $s$ is the smallest among all such ideals and expressions. We argue by induction on $s$. Since $Q_1\subseteq Q$ and $Q_1^{\sat}=Q^{\sat}$, the quotient $Q/Q_1$ has finite length. By the definition of regularity via local cohomology, we have $\reg(Q)\leq\reg(Q_1)$. Hence it is harmless to assume $Q=Q_1=\sum_{i=1}^{s}I_{B_i}$.

If $s=1$, then
\[\reg(Q)=\reg(I_{B_1})\leq\reg(I_{[k]}),\]
by the discussion following Proposition~\ref{prop:regularity-decreasing}.
Suppose in the following $s\geq2$. Write $Q'=\sum_{j=1}^{s-1}I_{B_j}$. Note that
\begin{enumerate}
    \item $Q=Q'+I_{B_s}$ by definition;
    \item The ideal $\sum_{j=1}^{s-1}I_{B_j\cup B_s}$ is contained in $Q'\cap I_{B_s}$ and has the same saturation, by almost distributivity of $\mathcal{L}$;
    \item The ideals $Q'$ and $Q'\cap I_{B_s}$ therefore admit a sum-of-intersections ideal contained in each, with the same saturation and with fewer than $s$ summands. Hence by induction on $s$, we have
    \[
    \max\{\reg(Q'),\reg(Q'\cap I_{B_s})\}\leq\reg(I_{[k]}).
    \]
\end{enumerate}
Finally, to the short exact sequence
\[
0\rightarrow Q'\cap I_{B_s}
\rightarrow Q'\oplus I_{B_s}
\rightarrow Q\rightarrow0
\]
applying the regularity lemma yields
\[
\reg(Q)\leq
\max\{\reg(Q'),\reg(I_{B_s}),\reg(Q'\cap I_{B_s})-1\}
\leq\reg(I_{[k]}).
\]
\end{proof}

\section{Generalized star configurations}\label{sec:generalized-star}
Throughout this section, we let $k,d_1,\ldots,d_k$ be positive integers. 
Let $\{\ell_{i,j}:i\in [k], j\in [d_i]\}$ be a collection of linear forms.
% In this section, these linear forms can be arbitrary.
Let $P_i\assign (\ell_{i,1},\ldots,\ell_{i,d_i})$ be an ideal of $S$ for $i\in [k]$. From these ideals we construct three types of ideals as below. For $1\le c\le k$, we define
\begin{align*}
I_{k,c}&\assign \bigcap_{\substack{A\subseteq[k]\\|A|=c}}\left(\sum_{i\in A}P_i\right),\\
K_{k,c}&\assign \sum_{\substack{A\subseteq[k]\\|A|=k-c+1}}\left(\bigcap_{i\in A}P_i\right),\\
J_{k,c}&\assign \sum_{\substack{A\subseteq[k]\\|A|=k-c+1}}\left(\prod_{i\in A}P_i\right).
\end{align*}
The ideal $I_{k,c}$ is saturated with primary components being reduced linear subspaces, therefore defines a subspace arrangement which we call it the \emph{generalized star configuration} associated to the arrangement defined by $P_1\cap\ldots\cap P_k$. By formally expanding the intersections over sums in the expression of $I_{k,c}$ and then removing the redundant summands, we obtain the ideal $K_{k,c}$ with a sum-of-intersections expression. The power of such expression has already been seen through the proof of Theorem~\ref{thm:lattice-regularity-comparison}. Replacing the intersection operation in $K_{k,c}$ with product yields the ideal $J_{k,c}$, which possesses rich algebraic properties as $J_{k,1}=\prod_{i=1}^k P_i$ does.

\subsection{A uniform regularity bound}
We first control the regularity of the three ideals via approximation systems of Derksen and Sidman \cite{derksensidman2004}. 
\begin{proposition}\label{prop:star-quotient-approximations}
Assume $\sum_{i=1}^k P_i=\mf$, and let $1\leq c\leq k$.
For $i\in[k]$, define the following ideals 
\begin{align*}
A_i&:=\bigcap_{\substack{A\subseteq[k]\setminus\{i\}\\|A|=c}}\left(\sum_{j\in A}P_j\right),\\
B_i&:=\sum_{\substack{A\subseteq[k]\setminus\{i\}\\|A|=k-c}}\left(\prod_{j\in A}P_j\right),\\
C_i&:=\sum_{\substack{A\subseteq[k]\setminus\{i\}\\|A|=k-c}}\left(\bigcap_{j\in A}P_j\right).
\end{align*}
Here an empty intersection or product of ideals is understood to be $S$.
Then the natural quotient maps give the following approximation systems of degree one (Definition~\ref{def:approximation-system}):
\begin{enumerate}
\item $S/\I{k}{c}$ is approximated by $S/A_i$, $i\in[k]$;
\item $S/\J{k}{c}$ is approximated by $S/B_i$, $i\in[k]$;
\item $S/\K{k}{c}$ is approximated by $S/C_i$, $i\in[k]$.
\end{enumerate}
\end{proposition}

\begin{proof}
It is straightforward to verify
\begin{align*}
P_iA_i&\subseteq\I{k}{c}\subseteq A_i,\\
P_iB_i&\subseteq\J{k}{c}\subseteq B_i,\\
P_iC_i&\subseteq\K{k}{c}\subseteq C_i,
\end{align*}
and the assertions follow from definition.
\end{proof}

\begin{proposition}\label{prop:reg-IJK}
With $1\leq c\leq k$, we have
\[
\max\{\reg(I_{k,c}),\reg(J_{k,c}),\reg(K_{k,c})\}\leq k-c+1.
\]
\end{proposition}

\begin{proof}
We argue by induction on $n$ and $k$. The case $n=0$ is immediate. If $c=k$, all three ideals coincide with $\sum_{i=1}^k P_i$ and the assertion follows. Assume now $c<k$.

If $\sum_{i=1}^k P_i\ne\mf$, all three ideals are extended from a smaller polynomial ring, so the assertions follow by induction on $n$ and invariance of regularity under polynomial extension. We may therefore assume $\sum_{i=1}^k P_i=\mf$.

Let $M$ be $S/I_{k,c}$ (respectively, $S/J_{k,c}, S/K_{k,c}$)
and let $M_i$ be $S/A_i$ (respectively, $S/B_i, S/C_i$). Thus $M_1,\ldots,M_k$ form an approximation
system for $M$ of degree one given by
Proposition~\ref{prop:star-quotient-approximations}.
By induction on $k$, we have $\reg(M_i)\leq k-c-1$
for every $i\in[k]$. Since $M$ is generated in degree zero,
Proposition~\ref{prop:approximation-regularity}, applied
with $a=k-c$, yields $\reg(M)\leq k-c$.
This proves the assertion.
\end{proof}

\subsection{Primary decomposition of $J_{k,c}$}
We recall the primary decomposition of a product of linear ideals due to Conca--Herzog.
\begin{proposition}[{\cite[Lemma~3.2]{conca2003Castelnuovo}}]
\label{prop:product-primary-decomposition}
A possibly redundant primary decomposition of $J_{k,1}=\prod_{i=1}^kP_i$ is given by
\[
J_{k,1}
=\bigcap_{\varnothing\ne A\subseteq[k]}\left(\sum_{i\in A}P_i\right)^{|A|}.
\]
Each factor is primary, being a power of a linear prime ideal. 
\end{proposition}

Based on this we further obtain a primary decomposition for $\J{k}{c}$.

\begin{proposition}\label{prop:prim-dec}
Let $P_1,\ldots,P_k$ be the defining ideals of a subspace arrangement and let $1\leq c\leq k$. A possibly redundant primary decomposition of $J_{k,c}$ is given by
\begin{equation}\label{eq:prim-dec}
J_{k,c}=\bigcap_{\substack{A\subseteq[k]\\|A|\geq c}}
\left(\sum_{i\in A}P_i\right)^{|A|-c+1}.
\end{equation}
\end{proposition}

\begin{proof}
Let $t$ be an independent variable over $S$. 
Define $\widetilde{S}:=S[t]$ as the standard graded polynomial ring with variables $t,x_0,\ldots,x_n$. Set 
\[
\widetilde{P}_i:=(t)+P_i\widetilde{S} \subset \widetilde{S}, \qquad (1\le i \le k)
\]
where $P_i\widetilde{S}$ is the extension of $P_i$ with respect to the natural inclusion $S\hookrightarrow \widetilde{S}$. We first consider the standard grading on $\widetilde{S}$, that is $\deg(x_i)=\deg(t)=1$. Under this grading the generators of $P_i$ remain linear forms in $\widetilde{S}$, thus the ideal $\widetilde{P}_i$ of $\widetilde{S}$ is a linear ideal.

For $A\subseteq [k]$, set $\widetilde{J}_{A}\assign \prod_{i\in A}\widetilde{P}_i$. 
Proposition \ref{prop:product-primary-decomposition} yields a primary decomposition 
\begin{equation}
\widetilde{J}_{[k]}=
\bigcap_{\emptyset \ne A\subseteq [k]} 
\left(\sum_{j\in A}\widetilde{P}_j\right)^{|A|}.
\label{eq:prod-prim-decomp}
\end{equation}
Now consider the $t$-grading on $S$, that is $\deg(x_i)=0,\deg(t)=1$. Taking the $t$-degree $(c-1)$ components of both sides of
\eqref{eq:prod-prim-decomp}, one reads out the asserted equality at once.
\end{proof}

\begin{corollary}\label{cor:genericJisI}
    Assume that $P_1,\ldots,P_k$ are linearly general, that is, 
    \[
    \dim_{\KK}(\sum_{i\in A}[P_i]_1) =
    \min\left\{\sum_{i\in A}\dim_{\KK}[P_i]_1,n+1\right\}\qquad(A\subseteq[k]).
    \]
    Then \[\J{k}{c}=\I{k}{c}\cap \mf^{k-c+1}.\]
\end{corollary}

\begin{proof}
By Proposition~\ref{prop:prim-dec} and the definition of $J_{k,c}$, we have $J_{k,c}\subseteq I_{k,c}\cap\mf^{k-c+1}$. For the reverse inclusion, it suffices to show that every factor in \eqref{eq:prim-dec} contains $I_{k,c}\cap\mf^{k-c+1}$.

Fix $A\subseteq[k]$ with $|A|\geq c$. If $\sum_{i\in A}P_i=\mf$, then
\[
\left(\sum_{i\in A}P_i\right)^{|A|-c+1}\supseteq\mf^{k-c+1}.
\]
Otherwise, by linear generality, the ideals $P_i$ for $i\in A$ are generated by pairwise disjoint sets of linear coordinates. By distributivity of the lattice of monomial ideals, and since intersections of ideals generated by disjoint sets of variables equal their products, we have
\[
I_{k,c}\subseteq
\bigcap_{\substack{B\subseteq A\\|B|=c}}\left(\sum_{i\in B}P_i\right)
=\sum_{\substack{B\subseteq A\\|B|=|A|-c+1}}\left(\prod_{i\in B}P_i\right)
\subseteq\left(\sum_{i\in A}P_i\right)^{|A|-c+1}.
\]
This proves the desired inclusion.
\end{proof}

\subsection{Local cohomology modules}
Similar to \cite{conca2026Complex}, in this subsection we establish a connection between
the cohomology modules of $\mathbb{S}_{k,c}$ and the local cohomology of the generalized star configuration.
\begin{theorem}\label{thm:identify-local-coh}
    Let $P_1,\cdots,P_k$ be a collection of linear ideals
    If they are linearly general,
    then for all $\nu > 0$, there is an isomorphism
\begin{align*}
[H^p(\mathbb{S}_{k,c})]_{\nu} \cong H_{\mathfrak{m}}^{p}(S/I_{k,c})_{\nu}.
\end{align*}
% If $\nu<0$, furthermore $P_1,\cdots,P_k$ have the same height $g$, then.
\end{theorem}

\begin{proof}
  By Proposition~\ref{prop:linear-ideal-lattice-distributive} (4), the complex $\mathbb{S}_{k,c}$ is almost exact, so the sheafification of $T_{k,c}[1]$,
  denoted by $\mathcal{T}[1]$, is a complex of $\mathcal{O}_{\mathbb{P}^n}$-modules,
  whose cohomology modules in positive cohomological positions vanishes,
  whose 0th cohomology module is the structure sheaf $\mathcal{O}_{k,c}$ of the generalized star configuration.
  Consider the two hyper-cohomology spectral
  sequences (see section 5.7 of \cite{Weibel1994}) associated to $\mathcal{T}[1]$ and the functor 
  $\Gamma (\mathbb{P}^n,-(\nu))$
  
  One spectral sequence has second page equal to
  \[ {}^{\backprime} E^{p,q}_2 \assign R^p \Gamma%_{\geq 0}
  (H^q( \mathcal{T}[1](\nu) ))=
  \left\{\begin{array}{ll}
       H^p%_{\geq 0}
       (\mathbb{P}^n, \mathcal{O}_{k, c}(\nu)) & q = 0\\
       0 & q \neq 0
     \end{array}\right. ,\]
  which degenerates from the second page.
 
  The other has first page equal to
  \begin{align*}
    {}^{\backprime\backprime} E^{p, q}_1 \assign
    & R^q \Gamma%_{\geq 0}
    (\mathcal{T}[1]^p (\nu)) \\
    = & \bigoplus_{A:|A|=p+c} H^q%_{\geq 0}
    (\mathbb{P}^n,
    \mathcal{O}_{ \Proj(S/K_A) }(\nu) )
    ^{\oplus \binom{p+c-1}{p}}
    \end{align*}
When $\nu> 0$, $H^q(\mathbb{P}^n,\mathcal{O}_{ \Proj(S/K_A) }(\nu) )$ is nonvanishing only if $q=0$, hence so is ${}^{\backprime\backprime} E^{p, q}_1$. Since
\[ H^0(\mathbb{P}^n,\mathcal{O}_{\Proj(S/K_A)}(\nu))=[S/K_A]_{\nu}, \]
we see ${}^{\backprime\backprime} E^{\bullet, 0}_1$ is exactly the degree-$\nu$ strand of $T_{k,c}[1]$. Consequently the second page ${}^{\backprime\backprime} E^{p, 0}_2=[H^{p+1}(T_{k,c})]_{\nu}$ and degenerates.
% If $\nu <0$, then ${}^{\backprime\backprime} E^{p, q}_1$ is nonvanishing only when $q=d_A$, % i.e., $(p,q)$ satisfies $\max\{n+1-g(c+p),0\}$
% Since \[ H^{d_A}(\mathbb{P}^n,\mathcal{O}_{\Proj(S/K_A)}(\nu))=(S/K_A)_{-\nu-d_A} \]
  
Since ${}^{\backprime} E^{p, q}_r,{}^{\backprime\backprime} E^{p, q}_r$
converge to the same limit, we see:
% if $\nu\geq 0$,
  when $p > 0$,
  \begin{align*}
    H^p(\mathbb{P}^n,\mathcal{O}_{k, c}(\nu))
    &= {}^{\backprime} E^{p, 0}_2={}^{\backprime\backprime} E^{p, 0}_2\\
    &= [H^{p+1}(T_{k,c})]_{\nu}\\
    &= [H^{p+1}(\mathbb{S}_{k,c})]_{\nu}
  \end{align*}
  By Grothendieck-Serre correspondence (see section 20 of \cite{Brodmann2012local}),
  $$ H^p(\mathbb{P}^n,\mathcal{O}_{k, c}(\nu))\cong[H^{p + 1}_{\mathfrak{m}} (S/I_{k,c})]_{\nu},$$
  so $[H^{p + 1}_{\mathfrak{m}} (S/I_{k,c})]_{\nu}\cong [H^{p+1}(\mathbb{S}_{k,c})]_{\nu}$;
  when $p = 0$, we have natural isomorphisms:
  \begin{align*}
    H^0(\mathbb{P}^n,\mathcal{O}_{k, c}(\nu))
    &= {}^{\backprime} E^{0, 0}_2={}^{\backprime\backprime} E^{0, 0}_2\\
    &= [H^{1}(T_{k,c})]_{\nu}
  \end{align*}
By Grothendieck-Serre correspondence, $$[H^1_{\mathfrak{m}} (S/I_{k,c})]_{\nu}=
\Coker(S/I_{k,c}\rightarrow H^0(\mathbb{P}^n, \mathcal{O}_{k, c}(\nu))).$$
Combined with $$H^1(\mathbb{S}_{k, c}) = \Coker (S/\I{k}{c} \rightarrow H^1(T_{k,c})),$$
we obtain $$[H^1_{\mathfrak{m}} (S/I_{k,c})]_{\nu}=[H^1(\mathbb{S}_{k, c})]_{\nu}.$$
\end{proof}

\printbibliography

\end{document}